\documentclass[11pt]{article}

\usepackage[T1]{fontenc}
\usepackage{xcolor}
\usepackage{amsmath,amssymb,amsthm,mathtools}
\usepackage[margin=1.08in]{geometry}
\usepackage[hidelinks]{hyperref}

\newtheorem{theorem}{Theorem}[section]
\newtheorem{proposition}[theorem]{Proposition}
\newtheorem{lemma}[theorem]{Lemma}
\newtheorem{corollary}[theorem]{Corollary}
\theoremstyle{definition}
\newtheorem{definition}[theorem]{Definition}
\newtheorem{example}[theorem]{Example}
\theoremstyle{remark}
\newtheorem{remark}[theorem]{Remark}

\newcommand{\LX}{\mathcal L_X}
\newcommand{\U}{\mathcal U}
\newcommand{\B}{\mathcal B}
\newcommand{\nA}{\mathcal A_R(X)}
\newcommand{\nD}{\mathcal D_R(X)}
\newcommand{\tA}{\widetilde{\mathcal A}_R(X)}
\newcommand{\tD}{\widetilde{\mathcal D}_R(X)}
\newcommand{\cyl}[2]{C(#1,#2)}
\newcommand{\fol}[1]{F_{#1}}
\newcommand{\cylinder}[1]{Z_{#1}}

\newcommand{\Ext}{\operatorname{Ext}_1}
\newcommand{\revision}[1]{#1}

\title{Strongly Graded Subshift Algebras:\\
Eventual Surjectivity and Local Condition~\texorpdfstring{\((Y)\)}{(Y)}}
\author{Daniel Gon\c{c}alves\thanks{Departamento de Matem\'atica,
Universidade Federal de Santa Catarina, 88040-970 Florian\'opolis,
SC, Brazil. E-mail: \texttt{daemig@gmail.com}.}
\and
Sofia Meneghel Silva\thanks{Departamento de Matem\'atica,
Universidade Federal de Santa Catarina, 88040-970 Florian\'opolis,
SC, Brazil. E-mail: \texttt{sofia.meneghel@posgrad.ufsc.br}.}}
\date{}

\hypersetup{
  pdftitle={Strongly Graded Subshift Algebras: Eventual Surjectivity and Local Condition (Y)},
  pdfauthor={Daniel Gonçalves and Sofia Meneghel Silva},
  pdfsubject={Strong gradings of subshift algebras over arbitrary alphabets},
  pdfkeywords={strongly graded rings, partial skew group rings, subshift algebras, eventual surjectivity, Condition (Y)}
}

\begin{document}
\maketitle

\begin{abstract}
We characterise strongness of the canonical integer gradings on both
algebras associated with a one-sided subshift over an arbitrary
alphabet: the possibly nonunital algebra \(\mathcal A_R(X)\) and its
unital counterpart \(\widetilde{\mathcal A}_R(X)\).  The main tool is
a criterion for the grading of an \(s\)-unital partial skew group ring
\(D\rtimes_\alpha G\), coarsened by a homomorphism
\(\omega:G\to\mathbb Z\): it is strong precisely when
\[
 D=\sum_{\omega(g)=1}D_g
 \qquad\text{and}\qquad
 D=\sum_{\omega(g)=-1}D_g.
\]
For \(\mathcal A_R(X)\), these identities become a finite
right-extension condition and a Boolean-local finite-cover form of
Condition~\((Y)\).  The bound and the finite family of witnesses may
depend on the local unit.  For \(\widetilde{\mathcal A}_R(X)\), a
global finite cover is required for each of the two degrees.
Equivalently, the effective alphabet
is finite and the shift is eventually surjective, in the sense that
the descending image chain stabilises after finitely many steps.  We
prove that eventual surjectivity is equivalent, over every alphabet,
to bounded Condition~\((Y)\).  We give an infinite-alphabet example
for which \(\mathcal A_R(X)\) is nonunital and strongly graded, and an
example showing that ordinary pointwise Condition~\((Y)\) does not
suffice.  As applications, we prove that strong grading of the unital
algebra is invariant under product-topology conjugacy, whereas for the
possibly nonunital algebra it is invariant under OTW conjugacy but not
under product-topology conjugacy.  Over a field, strong grading of
either subshift algebra forces the socle of the unital algebra to be
strongly graded, while the converse fails.  We also recover the known
characterisation of strong grading for ultragraph Leavitt path
algebras, including directed graphs as the singleton-range case.
\end{abstract}



\section{Introduction}

Two algebraic constructions are naturally associated with a
one-sided subshift \(X\) over an arbitrary alphabet
\cite{BoavaCastroGoncalvesVanWyk}. The algebra
\(\widetilde{\mathcal A}_R(X)\) is unital by definition and is
constructed from the Boolean algebra generated by all sets
\(C(\alpha,\beta)\), including \(C(\varnothing,\varnothing)=X\).
In contrast, the algebra \(\mathcal A_R(X)\) is constructed from
the generalised Boolean algebra generated by the sets
\(C(\alpha,\beta)\) with
\((\alpha,\beta)\neq(\varnothing,\varnothing)\), and need not be
unital. If it is unital, the two algebras coincide; otherwise,
\(\widetilde{\mathcal A}_R(X)\) is its unitisation.

Our purpose is to characterise when the canonical
\(\mathbb Z\)-gradings of these algebras are strong. The distinction
between the two algebras is essential. In the unital case, strong
grading requires finite covers of the whole space \(X\) by ranges
of degree \(1\) and of degree \(-1\), respectively. The former
forces the effective alphabet to be finite, \revision{in which case} the latter
\revision{is equivalent} to a uniform, bounded-prefix form of Condition~\((Y)\).
We show that this condition is equivalent to finite stabilisation
of the image chain
\[
 X\supseteq\sigma(X)\supseteq\sigma^2(X)\supseteq\cdots.
\]
Following Shultz \cite[Definition~4.1]{Shultz}, we refer to this
property as eventual surjectivity. Thus, strong grading of the
unital algebra admits the following dynamical characterisation:
\[
 \widetilde{\mathcal A}_R(X)\text{ is strongly graded}
 \quad\Longleftrightarrow\quad
 \mathcal A_X\text{ is finite and \(X\) is eventually surjective}.
\]
In the possibly nonunital case, the finite-cover conditions are
imposed on each Boolean local unit rather than on the whole
space \(X\). This allows for strongly graded algebras over
infinite alphabets and leads to a local characterisation.

These characterisations also clarify the behaviour of strong
grading under conjugacy. Product-topology conjugacy preserves
compactness and the stabilisation index of the image chain, and
hence preserves strong grading of the unital algebra. However,
the local finite-cover conditions for \(\mathcal A_R(X)\) are not
invariant under product-topology conjugacy: an infinite
out-splitting yields conjugate subshifts whose \revision{possibly} nonunital algebras
differ with respect to strong grading. In contrast, OTW conjugacy
preserves strong grading of both algebras, since the graded
isomorphism between the unital algebras established in
\cite[Theorem~7.6]{BoavaCastroGoncalvesVanWyk} restricts canonically
to the \revision{possibly} nonunital algebras.

A further connection arises with the socle studied in
\cite{GoncalvesRoyerSocle}. Over a field, strong grading of either
subshift algebra implies the pointwise predecessor condition
that characterises strong grading of the socle of the unital
algebra. This implication does not follow merely from the fact
that the socle is a graded ideal, and its converse is false.

The common algebraic mechanism underlying these results is a
range-ideal criterion for partial skew group rings whose natural
group gradings are coarsened by a homomorphism
\(\omega:G\to\mathbb Z\). When \(G\) is free and \(\omega\) assigns
\(1\) to each free generator, it is the usual exponent-sum map.
The resulting grading is the quotient grading induced by
\(\ker\omega\). Induced quotient gradings of
\(\varepsilon\)-strongly graded rings were studied in
\cite{Lannstrom}; our criterion provides an explicit
characterisation of strong grading for \(s\)-unital partial
actions.

Alternatively, the strong-grading characterisations for subshift
algebras can be approached through their groupoid realisations
and the general results of Clark, Hazrat and Rigby
\cite{ClarkHazratRigby}, which relate strong grading of ample
groupoids to that of their associated Steinberg algebras.
Here, we adopt a direct algebraic approach via partial skew
group rings.

Section~\ref{sec:background} collects the required background on
product-topology and OTW subshifts, the two subshift algebras,
strong gradings, and partial skew group rings. After establishing
the general criterion, we recall the restricted partial skew group ring
model of \(\mathcal A_R(X)\) from
\cite[Theorem~5.10]{BoavaCastroGoncalvesVanWyk}, derive its
local-cover characterisation, identify bounded Condition~\((Y)\)
with eventual surjectivity, and treat the global unital case.
We then relate the general criterion to ultragraph Leavitt path
algebras, recovering row-finiteness with no sinks and
Condition~\((Y)\) from the positive and negative \revision{degree conditions
together}. Since directed graphs are precisely the ultragraphs
whose edge ranges are singletons, no separate graph treatment is
needed.
Finally, we present applications to product-topology and OTW
conjugacy and to the socle.

\section{Background and preliminaries}\label{sec:background}

\subsection{Product-topology and OTW subshifts}

Let \(\mathcal A\) be an arbitrary discrete alphabet and equip
\(\mathcal A^{\mathbb N}\) with the product topology. Let
\[
 \sigma(x_0x_1x_2\cdots)=x_1x_2x_3\cdots
\]
denote the shift map. A \emph{one-sided subshift} is a nonempty
closed subset \(X\subseteq\mathcal A^{\mathbb N}\) satisfying
\(\sigma(X)\subseteq X\). Its language is
\[
 \mathcal L_X=\bigcup_{n\geq0}\mathcal L_n(X),
\]
where \(\mathcal L_n(X)\) is the set of words of length \(n\)
occurring in points of \(X\), with
\(\mathcal L_0(X)=\{\varnothing\}\). The \emph{effective alphabet} of
\(X\) is
\[
 \mathcal A_X=\{a\in\mathcal A:
 \text{\(a\) occurs in some point of \(X\)}\}.
\]
By shift invariance, \(\mathcal A_X\) coincides with the
first-coordinate projection of \(X\).

For an infinite alphabet, the OTW full shift \(\Sigma_{\mathcal A}\)
consists of all finite and infinite words over \(\mathcal A\),
including the empty word. The generalised cylinders
\[
 Z^{\mathrm{OTW}}(\gamma;F)
 =
 \{x\in\Sigma_{\mathcal A}:\text{\(x\) begins with \(\gamma\) and
 its next symbol, if present, is not in \(F\)}\},
\]
where \(\gamma\) is a finite word and \(F\subseteq\mathcal A\) is
finite, form a compact-open basis for a compact, totally
disconnected, Hausdorff topology on \(\Sigma_{\mathcal A}\)
\cite{OttTomfordeWillis}. The shift map extends to finite words by
deleting their first symbol and fixing the empty word.

The OTW subshift associated with \(X\) is
\[
 X^{\mathrm{OTW}}=X\cup X^{\mathrm{fin}},
\]
where
\[
 X^{\mathrm{fin}}
 =
 \left\{\gamma\in\mathcal L_X:
 \left|\{a\in\mathcal A:\gamma a\in\mathcal L_X\}\right|
 =\infty\right\}.
\]

For a finite alphabet, \(X^{\mathrm{fin}}=\emptyset\) and the OTW
topology coincides with the product topology. An \emph{OTW conjugacy}
is a length-preserving, shift-commuting homeomorphism between
OTW subshifts
\cite[Section~2 and Definition~7.1]{BoavaCastroGoncalvesVanWyk}.
Its restriction to the infinite parts is a product-topology
conjugacy, whereas the converse need not hold. This distinction
is reflected algebraically in Section~\ref{sec:conjugacy-socle}.

\subsection{The two subshift algebras}

For \(\alpha,\beta\in\mathcal L_X\), define
\[
 \cyl{\alpha}{\beta}
 =
 \{\,\beta x\in X:\alpha x\in X\,\}.
\]
In particular,
\[
 \cylinder{\beta}=\cyl{\varnothing}{\beta},
 \qquad
 \fol{\alpha}=\cyl{\alpha}{\varnothing},
 \qquad
 \cyl{\alpha}{\beta}
 =
 \beta(\fol{\alpha}\cap\fol{\beta}).
\]
Let \(\B\) be the generalised Boolean algebra generated by
the sets \(\cyl{\alpha}{\beta}\) with
\((\alpha,\beta)\neq(\varnothing,\varnothing)\), and let \(\U\) be
the Boolean algebra obtained from \(\B\) by adjoining
\(\cyl{\varnothing}{\varnothing}=X\).

\revision{In all algebraic constructions associated with \(X\), we use
the effective alphabet \(\mathcal A_X\).}
Let \(R\) be a nonzero commutative unital ring. The \emph{subshift
algebra} \(\nA\) and the \emph{unital subshift algebra} \(\tA\) are
the universal \(R\)-algebras introduced in
\cite[Definitions~3.3 and~4.1]{BoavaCastroGoncalvesVanWyk},
generated by projections \(p_A\) for \(A\in\B\) and \(A\in\U\),
respectively, and by symbols \(s_a,s_a^*\) for \(a\in\revision{\mathcal A_X}\).
The defining relations include the Boolean relations for the
\(p_A\)'s, the partial-isometry relations for \(s_a,s_a^*\), and
\begin{equation}\label{eq:subshift-projection}
 (s_\beta s_\alpha^*)(s_\alpha s_\beta^*)
 =
 p_{\cyl{\alpha}{\beta}}.
\end{equation}
In \(\nA\), the case \((\alpha,\beta)=(\varnothing,\varnothing)\)
is excluded from \eqref{eq:subshift-projection}, and empty-word
factors are omitted. Both algebras carry canonical
\(\mathbb Z\)-gradings, with
\[
 \mathcal A_R(X)_n
 =
 \operatorname{span}_R
 \{s_\alpha p_A s_\beta^*:A\in\B,\ 
   |\alpha|-|\beta|=n\},
\]
and analogously for \(\tA\) with \(A\in\U\).
If \(\nA\) is unital, the two algebras coincide; otherwise,
\(\tA\) is the unitisation of \(\nA\)
\cite[Proposition~4.8]{BoavaCastroGoncalvesVanWyk}.

\subsection{Strong gradings and partial skew group rings}

A \(\mathbb Z\)-graded ring \(S=\bigoplus_{n\in\mathbb Z}S_n\) is
\emph{strongly graded} if
\[
 S_nS_m=S_{n+m}
 \qquad(m,n\in\mathbb Z).
\]
We do not assume \(S\) to be unital. A ring \(D\) is
\emph{\(s\)-unital} if, for every finite subset \(F\subseteq D\),
there exists \(u\in D\) such that \(ux=xu=x\) for all \(x\in F\).

Let \(D\) be a commutative \(s\)-unital ring, \(G\) a group, and
$
 \alpha=\bigl(\{D_g\}_{g\in G},\{\alpha_g\}_{g\in G}\bigr)
$
a partial action of \(G\) on \(D\), where each \(D_g\) is an
\(s\)-unital ideal and
\(\alpha_g:D_{g^{-1}}\longrightarrow D_g\) is an isomorphism.
The associated partial skew group ring is denoted by
\[
 S=D\rtimes_\alpha G
   =\bigoplus_{g\in G}D_g\delta_g,
\]
with multiplication given by
\begin{equation}\label{eq:partial-multiplication}
 (a_g\delta_g)(b_h\delta_h)
 =
 \alpha_g\bigl(\alpha_{g^{-1}}(a_g)b_h\bigr)\delta_{gh}.
\end{equation}
The \(s\)-unitality of the ideals \(D_g\) ensures that this
multiplication is associative \cite[Theorem~3.1]{DokuchaevExel}.

Given a group homomorphism \(\omega:G\longrightarrow\mathbb Z\),
the natural \(G\)-grading of \(S\) induces a
\(\mathbb Z\)-grading by setting
\begin{equation}\label{eq:coarsened-grading}
 S_n
 =
 \bigoplus_{\omega(g)=n}D_g\delta_g,
 \qquad n\in\mathbb Z.
\end{equation}

Partial skew group rings provide algebraic models for Leavitt
path algebras \cite{GoncalvesRoyerLPA}, ultragraph Leavitt path
algebras \cite{GoncalvesRoyerUltraPS}, and subshift algebras
\cite{BoavaCastroGoncalvesVanWyk}, and have proved useful in the
study of injectivity and uniqueness theorems. In these models,
the coarsened grading recovers the canonical integer grading.
The next section establishes a criterion for this grading to
be strong.

\section{A strong-grading criterion for partial skew group rings}
\label{sec:partial-skew-criterion}

Strong grading of a partial skew group ring is governed by how the
domains of the partial action overlap under multiplication.  Before
specialising to subshifts, we isolate this mechanism in a general
algebraic setting.

Throughout this section, let \(G\) be a group, let \(D\) be a
commutative ring, and let
\[
 \alpha=\bigl(\{D_g\}_{g\in G},\{\alpha_g\}_{g\in G}\bigr)
\]
be a partial action of \(G\) on \(D\), with each \(D_g\) an
\(s\)-unital ideal of \(D\).  We write
\[
 D\rtimes_\alpha G
   =\bigoplus_{g\in G}D_g\delta_g
\]
for the corresponding partial skew group ring.

We first record the elementary product formula from which the
strong-grading criterion will follow.

\begin{lemma}\label{lem:component-product}
Let \(G\) be a group and let
\(\alpha=(\{D_g\}_{g\in G},\{\alpha_g\}_{g\in G})\) be a partial
action of \(G\) on a commutative ring \(D\), with each \(D_g\) an
\(s\)-unital ideal.  Then, in \(D\rtimes_\alpha G\), one has
\[
 (D_g\delta_g)(D_h\delta_h)
 =
 D_gD_{gh}\delta_{gh}
 \qquad(g,h\in G).
\]
\end{lemma}

\begin{proof}
The multiplication rule in
\(D\rtimes_\alpha G\) gives
\[
 (D_g\delta_g)(D_h\delta_h)
 =
 \alpha_g(D_{g^{-1}}D_h)\delta_{gh}.
\]
For \(s\)-unital ideals \(I\) and \(J\) of \(D\), one has
\(IJ=I\cap J\). Indeed, the inclusion \(IJ\subseteq I\cap J\) is
immediate. Conversely, if \(x\in I\cap J\), choose \(u\in I\)
such that \(ux=x\). Then \(x=ux\in IJ\).

Consequently, $
 D_{g^{-1}}D_h=D_{g^{-1}}\cap D_h.$
Using the partial-action axiom
$
 \alpha_g(D_{g^{-1}}\cap D_h)=D_g\cap D_{gh},$
and applying once more the equality between products and
intersections of \(s\)-unital ideals, we obtain $
 \alpha_g(D_{g^{-1}}D_h)
 =
 D_g\cap D_{gh}
 =
 D_gD_{gh}$ and the result follows. 
\end{proof}

Given a group homomorphism $
 \omega:G\longrightarrow\mathbb Z,$
the ring  $D\rtimes_\alpha G$ carries the induced \(\mathbb Z\)-grading
\[ S_n=\bigoplus_{\omega(g)=n}D_g\delta_g
 \qquad(n\in\mathbb Z).
\]
For the partial actions associated with subshifts, \(G\) is a free
group and \(\omega\) is the exponent-sum homomorphism described below.

\begin{remark}[The free-group exponent-sum homomorphism]
Let \(\mathcal E\) be an arbitrary set and let
\(G=\mathbb F(\mathcal E)\) be the free group on \(\mathcal E\).

The map
\[
 \mathcal E\longrightarrow\mathbb Z,\qquad e\longmapsto 1,
\]
extends, by the universal property of the free group, to a unique
group homomorphism
\[
 \omega:\mathbb F(\mathcal E)\longrightarrow\mathbb Z.
\]
Thus, if
\[
 g=e_1^{\varepsilon_1}\cdots e_k^{\varepsilon_k},
 \qquad \varepsilon_i\in\{1,-1\},
\]
is the reduced form of \(g\), then
\[
 \omega(g)=\varepsilon_1+\cdots+\varepsilon_k.
\]
In particular, \(\omega(g)\) is the signed exponent sum, rather than
the length of the reduced word.

\end{remark}

The following elementary criterion is due to Lundstr\"om and \"Oinert
\cite[Proposition~2.1]{LundstromOinert}. We recall it because it will
be used repeatedly.

\begin{lemma}\label{lem:graded-criterion}
Let \(T=\bigoplus_{n\in\mathbb Z}T_n\) be a, possibly nonunital,
\(\mathbb Z\)-graded ring satisfying
\[
 T_0T_n=T_n=T_nT_0
 \qquad(n\in\mathbb Z).
\]
Then \(T\) is strongly graded if and only if $
 T_1T_{-1}=T_0=T_{-1}T_1.$
\end{lemma}

For the coarsened grading \eqref{eq:coarsened-grading}, the hypothesis
of Lemma~\ref{lem:graded-criterion} is automatic.  Indeed, if
\(x=\sum_g a_g\delta_g\in S_n\), choose a common left unit in \(D\)
for the finitely many \(a_g\)'s.  Applying the same argument to the
finitely many \(\alpha_{g^{-1}}(a_g)\)'s gives a right unit from
\(D\delta_e\).  Hence
\begin{equation}\label{eq:degree-zero-units}
 S_0S_n=S_n=S_nS_0
 \qquad(n\in\mathbb Z).
\end{equation}

\begin{proposition}\label{prop:epsilon-cover}
With the convention of the beginning of this section, let   \(\omega:G\to\mathbb Z\) be a group
homomorphism, and equip
$ S=D\rtimes_\alpha G$
with the induced \(\mathbb Z\)-grading $ S_n=\bigoplus_{\omega(g)=n}D_g\delta_g,$ $ n\in\mathbb Z.$
For each \(\varepsilon\in\{1,-1\}\), the following conditions are
equivalent:
\begin{enumerate}
\item[\textup{(i)}]
\(S_\varepsilon S_{-\varepsilon}=S_0\);

\item[\textup{(ii)}]
\(D=\displaystyle\sum_{\omega(g)=\varepsilon}D_g\).
\end{enumerate}
\end{proposition}

\begin{proof}
Recall that, besides the coarsened \(\mathbb Z\)-grading, the partial
skew group ring has its natural \(G\)-grading.
Consider a product
\[
 (D_g\delta_g)(D_h\delta_h),
 \qquad
 \omega(g)=\varepsilon,\quad \omega(h)=-\varepsilon.
\]
This product belongs to the \(G\)-homogeneous component indexed by
$
 k=gh.$
Since $
 \omega(k)=\omega(g)+\omega(h)=0,$
we have \(k\in\ker\omega\).
Conversely, fix \(k\in\ker\omega\). For each \(g\in G\) satisfying
\(\omega(g)=\varepsilon\), the unique \(h\in G\) such that \(gh=k\) is $
 h=g^{-1}k,$
and
$
 \omega(h)
 =
 -\omega(g)+\omega(k)
 =
 -\varepsilon.$
Therefore, after grouping the products according to their natural
\(G\)-degree \(k\), Lemma~\ref{lem:component-product} gives
\begin{align}
 S_\varepsilon S_{-\varepsilon}
 &=
 \bigoplus_{k\in\ker\omega}
 \sum_{\omega(g)=\varepsilon}
 (D_g\delta_g)
 (D_{g^{-1}k}\delta_{g^{-1}k}) \notag\\
 &=
 \bigoplus_{k\in\ker\omega}
 \left(
   \sum_{\omega(g)=\varepsilon}D_gD_k
 \right)\delta_k.
 \label{eq:epsilon-product-decomposition}
\end{align}
On the other hand,
\[
 S_0=\bigoplus_{k\in\ker\omega}D_k\delta_k.
\]
Consequently, $
 S_\varepsilon S_{-\varepsilon}=S_0
$
if and only if
\begin{equation}\label{eq:epsilon-component-condition}
 D_k
 =
 \sum_{\omega(g)=\varepsilon}D_gD_k
 \qquad\text{for every }k\in\ker\omega.
\end{equation}

Now, suppose that \textup{(ii)} holds, and fix \(k\in\ker\omega\).
The inclusion $\sum_{\omega(g)=\varepsilon}D_gD_k\subseteq D_k$
is immediate because \(D_k\) is an ideal. For the reverse inclusion,
let \(x\in D_k\). Since \(D\) is \(s\)-unital, there exists \(u\in D\)
such that \(ux=x\). By \textup{(ii)}, we may write
\[
 u=d_1+\cdots+d_q,
 \qquad
 d_i\in D_{g_i},\quad \omega(g_i)=\varepsilon.
\]
It follows that
\[
 x=ux=\sum_{i=1}^q d_ix
 \in
 \sum_{\omega(g)=\varepsilon}D_gD_k.
\]
Thus \eqref{eq:epsilon-component-condition} holds for every
\(k\in\ker\omega\), and hence
\(S_\varepsilon S_{-\varepsilon}=S_0\).

Conversely, suppose that \textup{(i)} holds. Taking \(k=e\) in
\eqref{eq:epsilon-component-condition}, and using \(D_e=D\), gives
$
 D
 =
 \sum_{\omega(g)=\varepsilon}D_gD.$
Since each \(D_g\) is an \(s\)-unital ideal of \(D\), one has
\(D_gD=D_g\). Therefore $
 D=\sum_{\omega(g)=\varepsilon}D_g,$
which is \textup{(ii)}.
\end{proof}

\begin{theorem}[General partial-skew-ring criterion]\label{thm:general}
Let \(D\) be a commutative \(s\)-unital ring, let
\(\alpha\) be a partial action of a group \(G\) on \(D\) by
\(s\)-unital ideals, and let \(\omega:G\to\mathbb Z\) be a
homomorphism.  Equip \(S=D\rtimes_\alpha G\) with the grading
\eqref{eq:coarsened-grading}.  The following are equivalent:
\begin{enumerate}
\item[\textup{(i)}]
\(S\) is strongly \(\mathbb Z\)-graded;

\item[\textup{(ii)}]
$ D=\sum_{\omega(g)=1}D_g
 \qquad\text{and}\qquad
 D=\sum_{\omega(g)=-1}D_g;
$

\item[\textup{(iii)}]
$
 D=\sum_{\omega(g)=n}D_g
 \qquad\text{for every }n\in\mathbb Z.
$
\end{enumerate}
\end{theorem}

\begin{proof}
By \eqref{eq:degree-zero-units} and
Lemma~\ref{lem:graded-criterion}, \(S\) is strongly graded if and
only if
\[
 S_1S_{-1}=S_0=S_{-1}S_1.
\]
Proposition~\ref{prop:epsilon-cover}, applied with
\(\varepsilon=1\) and \(\varepsilon=-1\), proves
\(\textup{(i)}\Longleftrightarrow\textup{(ii)}\).

Assume that \textup{(i)} holds, and fix \(n\in\mathbb Z\). Since
\(S\) is strongly graded, $
 S_nS_{-n}=S_0.$
We compare the components indexed by the identity element \(e\in G\)
in the natural \(G\)-homogeneous decomposition of these two spaces.
The \(e\)-component of \(S_0\) is
$
 D_e\delta_e=D\delta_e.$
 
A product of a \(G\)-homogeneous term \(D_g\delta_g\) from \(S_n\)
and a \(G\)-homogeneous term from \(S_{-n}\) contributes to the
\(e\)-component precisely when the second group index is \(g^{-1}\).
Moreover, if \(\omega(g)=n\), then
\(\omega(g^{-1})=-n\). Therefore,
Lemma~\ref{lem:component-product} gives
\begin{align*}
 \bigl(S_nS_{-n}\bigr)_e
 &=
 \sum_{\omega(g)=n}
 (D_g\delta_g)(D_{g^{-1}}\delta_{g^{-1}})\\
 &=
 \left(
   \sum_{\omega(g)=n}D_gD_e
 \right)\delta_e=
 \left(
   \sum_{\omega(g)=n}D_g
 \right)\delta_e.
\end{align*}

Comparing the \(e\)-components in \(S_nS_{-n}=S_0\), we obtain
$ D\delta_e
 =
 \left(
   \sum_{\omega(g)=n}D_g
 \right)\delta_e,
$
and hence
$
 D=\sum_{\omega(g)=n}D_g.$
Since \(n\in\mathbb Z\) was arbitrary, condition \textup{(iii)}
follows. Finally, \textup{(iii)} implies \textup{(ii)} by taking
\(n=1\) and \(n=-1\).
\end{proof}

\begin{remark}[Relation with induced quotient gradings]
\label{rem:lannstrom}
If \(\omega\) is surjective, the grading in
\eqref{eq:coarsened-grading} is the quotient grading associated with
the normal subgroup \(\ker\omega\), since
\(G/\ker\omega\cong\mathbb Z\).  Thus
Theorem~\ref{thm:general} belongs to the general circle of results on
induced quotient gradings; see \cite{Lannstrom} for the
\(\varepsilon\)-strong setting.  The content needed here is the
particularly concrete range-ideal formulation, including its
nonunital \(s\)-unital form.  We use it below as a structural tool
rather than as the main source of novelty.
\end{remark}

\begin{corollary}[Unital form]\label{cor:unital-general}
Assume that \(D\) is unital. Then condition \textup{(ii)} of
Theorem~\ref{thm:general} is equivalent to the existence of finite
sets \(P_\varepsilon\subseteq\omega^{-1}(\varepsilon)\), for
\(\varepsilon\in\{1,-1\}\), such that
\[
 D=\sum_{g\in P_\varepsilon}D_g.
\]
If, in addition, each \(D_g\) is generated by a central idempotent
\(1_g\), then these equalities are equivalent to
\[
 \bigvee_{g\in P_\varepsilon}1_g=1_D,
 \qquad \varepsilon\in\{1,-1\},
\]
where, for any finite set \(P\subseteq G\),
\[
 e_P:=\bigvee_{g\in P}1_g
 :=1_D-\prod_{g\in P}(1_D-1_g).
\]
\end{corollary}

\begin{proof}
Fix \(\varepsilon\in\{1,-1\}\). If
\[
 D=\sum_{\omega(g)=\varepsilon}D_g,
\]
then, since the sum is algebraic, there exists a finite set
\(P_\varepsilon\subseteq\omega^{-1}(\varepsilon)\) such that
\[
 1_D\in\sum_{g\in P_\varepsilon}D_g.
\]
As this sum is an ideal containing \(1_D\), it equals \(D\).
The converse follows immediately from
\[
 \sum_{g\in P_\varepsilon}D_g
 \subseteq\sum_{\omega(g)=\varepsilon}D_g
 \subseteq D.
\]

Now suppose that \(D_g=D1_g\), with \(1_g\) central and idempotent,
and let \(P\subseteq G\) be finite. Then \(e_P\) is a central
idempotent satisfying \(1_ge_P=1_g\) for every \(g\in P\). Hence
\[
 \sum_{g\in P}D1_g\subseteq De_P.
\]
Conversely, expanding the product defining \(e_P\) gives
\(e_P\in\sum_{g\in P}D1_g\), and thus
\(De_P\subseteq\sum_{g\in P}D1_g\). Therefore,
\[
 \sum_{g\in P}D_g=De_P.
\]
Since \(e_P\) is idempotent, it follows that
\[
 D=\sum_{g\in P}D_g
 \quad\Longleftrightarrow\quad
 D=De_P
 \quad\Longleftrightarrow\quad
 e_P=1_D.
\]
Taking \(P=P_\varepsilon\), for \(\varepsilon\in\{1,-1\}\),
completes the proof.
\end{proof}
\begin{remark}[Global versus local covers]\label{rem:global-local}
Suppose \(D\) is an algebra of functions on a set \(Y\), generated by
characteristic functions \(1_U\) for \(U\) in a generalised Boolean
algebra \(\mathcal B\) of subsets of \(Y\), and \(D_g=D1_{Y_g}\).
Assume that \(U\cap Y_g\in\mathcal B\) for all \(U\in\mathcal B\)
and \(g\in G\).  Then
\[
 D=\sum_{\omega(g)=\varepsilon}D_g
\]
means that every Boolean set \(U\) supporting a generator has a
finite cover
\[
 U\subseteq\bigcup_{g\in P_U}Y_g,
 \qquad
 P_U\subseteq\omega^{-1}(\varepsilon)\ \text{finite}.
\]
The equivalence follows by evaluating characteristic functions and
by disjointising a finite cover inside \(\mathcal B\).  If \(D\) is
unital and \(1_Y\in D\), it is enough to cover \(Y\) itself.  If \(D\)
is merely \(s\)-unital, the cover may depend on the local unit \(U\).
This distinction is central in the applications below.
\end{remark}

\section{Strong gradings of subshift algebras}
\label{sec:subshift-strong}

We now apply the range-ideal criterion to the two algebras recalled in
Section~\ref{sec:background}.  The unital model gives a global
finite-cover condition, whereas restriction to the ideal generated by
\(\B\) makes the same condition local.  Keeping these two levels
separate permits a precise infinite-alphabet statement.

Let \(\mathbb F=\mathbb F(\revision{\mathcal A_X})\).  The partial skew group ring
model of the unital algebra from
\cite[Theorem~5.9]{BoavaCastroGoncalvesVanWyk} gives a graded
isomorphism
\[
 \tA\cong\tD\rtimes_\tau\mathbb F,
\]
where \(\tD\) is the unital commutative algebra generated by the
characteristic functions of the sets in \(\mathcal U\).  Every
nonempty partial range has the form
\[
 W_{\beta\alpha^{-1}}
 =
 \cyl{\alpha}{\beta},
 \qquad
 D_{\beta\alpha^{-1}}
 =
 \tD\,1_{\cyl{\alpha}{\beta}},
\]
and
\[
 \omega(\beta\alpha^{-1})=|\beta|-|\alpha|.
\]
The coarsening of the free-group grading by \(\omega\) is exactly the
canonical integer grading.

\subsection{The restricted partial action and the possibly nonunital
algebra}

The partial-skew-group-ring realization needed in this section is
already established in
\cite[Theorem~5.10]{BoavaCastroGoncalvesVanWyk}.  Indeed,
\cite[Proposition~4.8]{BoavaCastroGoncalvesVanWyk} identifies
\(\nA\) with the graded subalgebra of \(\tA\) generated by the
elements \(s_a\) and \(s_a^*\), while
\cite[Theorem~5.9]{BoavaCastroGoncalvesVanWyk} realises \(\tA\) as a
partial skew group ring.  More directly,
\cite[Theorem~5.10]{BoavaCastroGoncalvesVanWyk} restricts the same
partial action to the coefficient algebra associated with \(\nA\)
and obtains a partial-skew-group-ring model for \(\nA\). 

We recall the restricted action only to fix notation and to record the
local-unit properties required when applying
Proposition~\ref{prop:epsilon-cover}.  Let
\[
 \nD
 =
 \operatorname{span}_R\{1_A:A\in\B\}
 \subseteq\tD.
\]
As observed immediately before
\cite[Theorem~5.10]{BoavaCastroGoncalvesVanWyk}, \(\nD\) is an ideal
of \(\tD\).  If
\[
 \tau=\bigl(\{D_g\}_{g\in\mathbb F},
             \{\tau_g\}_{g\in\mathbb F}\bigr)
\]
denotes the partial action on \(\tD\) constructed in
\cite[Subsection~5.1]{BoavaCastroGoncalvesVanWyk}, define
\[
 D_g^0
 =
 \{f\in D_g\cap\nD:\tau_{g^{-1}}(f)\in\nD\},
 \qquad g\in\mathbb F,
\]
and let
\[
 \tau_g^0
 =
 \left.\tau_g\right|_{D_{g^{-1}}^0}
 :
 D_{g^{-1}}^0\longrightarrow D_g^0.
\]
Thus \(\tau^0=(\{D_g^0\},\{\tau_g^0\})\) is the restricted partial
action denoted by \(\tau'\) in
\cite{BoavaCastroGoncalvesVanWyk}.

By
\cite[Proposition~4.4, Lemma~5.7 and
Theorem~5.10]{BoavaCastroGoncalvesVanWyk}, there is a graded
isomorphism
\begin{equation}\label{eq:nonunital-partial-skew-model}
 \nA
 \cong
 \nD\rtimes_{\tau^0}\mathbb F,
\end{equation}
under which
\[
 p_A\longmapsto1_A\delta_e,\qquad
 s_a\longmapsto1_{W_a}\delta_a,\qquad
 s_a^*\longmapsto1_{W_{a^{-1}}}\delta_{a^{-1}}.
\]
Here the grading on the partial skew group ring is induced by the
exponent-sum homomorphism
\(\omega:\mathbb F\to\mathbb Z\).

The following elementary observation is the only additional property
of this model that we shall need.

\begin{lemma}\label{lem:restricted-domains}
The coefficient algebra \(\nD\) is \(s\)-unital, and the domains of
the restricted partial action satisfy
\[
 D_e^0=\nD
 \qquad\text{and}\qquad
 D_g^0=D_g\quad(g\neq e).
\]
Consequently, every \(D_g^0\) is an \(s\)-unital ideal of \(\nD\).
For \(g\neq e\), the ideal \(D_g^0\) is either zero or unital.
\end{lemma}

\begin{proof}
Every element of \(\nD\) is a finite \(R\)-linear combination of
characteristic functions \(1_A\), with \(A\in\B\).  Given finitely
many elements of \(\nD\), let \(A\in\B\) be the union of the finitely
many sets appearing in such expressions.  Then \(1_A\) is a common
local unit for those elements.  Hence \(\nD\) is \(s\)-unital.

Since \(D_e=\tD\) and \(\tau_e\) is the identity map, the definition
of the restricted domain immediately gives
\[
 D_e^0=\nD.
\]

Now let \(g\neq e\).  If \(D_g=0\), then \(D_g^0=D_g\).  Otherwise,
the construction in
\cite[Subsection~5.1]{BoavaCastroGoncalvesVanWyk} gives
\[
 D_g=\tD\,1_{W_g},
\]
where \(W_g\) is a set of the form \(\cyl{\alpha}{\beta}\), where \(\alpha\) and \(\beta\)
are not both empty.  Thus \(W_g\in\B\), and hence
\(1_{W_g}\in\nD\).  Since \(\nD\) is an ideal of \(\tD\), it follows
that
\[
 D_g=\tD\,1_{W_g}=\nD\,1_{W_g}\subseteq\nD.
\]
The same argument applies to \(g^{-1}\), and therefore
\[
 \tau_{g^{-1}}(D_g)=D_{g^{-1}}\subseteq\nD.
\]
Every element of \(D_g\) consequently satisfies the defining
conditions for \(D_g^0\), so \(D_g^0=D_g\).

Finally, for \(g\neq e\) and \(D_g\neq0\), the characteristic
function \(1_{W_g}\) is the identity of \(D_g\).  Thus all the
restricted domains are \(s\)-unital.
\end{proof}

Since \(\omega(g)=\pm1\) implies \(g\neq e\),
Lemma~\ref{lem:restricted-domains} gives
\[
 \sum_{\omega(g)=\varepsilon}D_g^0
 =
 \sum_{\omega(g)=\varepsilon}D_g,
 \qquad \varepsilon\in\{1,-1\}.
\]
Therefore Proposition~\ref{prop:epsilon-cover} applies to
\eqref{eq:nonunital-partial-skew-model}, and its covering conditions
may be written using the original domains \(D_g\), without retaining
the superscript \(0\).

\begin{definition}[Finite degree-$n$ cover]\label{def:degree-cover}
Let \(B\subseteq X\) and \(n\in\mathbb Z\).
A finite family of sets
\(\{\cyl{\alpha_i}{\beta_i}\}_{i=1}^m\), with
\(\alpha_i,\beta_i\in\mathcal L_X\), is called a
\emph{finite degree-\(n\) cover} of \(B\) if
\[
 B\subseteq\bigcup_{i=1}^m\cyl{\alpha_i}{\beta_i}
 \qquad\text{and}\qquad
 |\beta_i|-|\alpha_i|=n
 \quad\text{for all }i=1,\ldots,m.
\]
\end{definition}

\begin{proposition}[Local cover criterion]\label{prop:local-covers}
Let \(\varepsilon\in\{1,-1\}\).  The following are equivalent:
\begin{enumerate}
\item[\textup{(i)}]
$
 \nA_\varepsilon\nA_{-\varepsilon}=\nA_0;
$

\item[\textup{(ii)}]
for every \(B\in\B\), there are finitely many pairs
\((\alpha_i,\beta_i)\in\LX^2\) such that
\[
 |\beta_i|-|\alpha_i|=\varepsilon
 \quad\text{and}\quad
 B\subseteq\bigcup_i\cyl{\alpha_i}{\beta_i}.
\]
\end{enumerate}
\end{proposition}

\begin{proof}
Apply Proposition~\ref{prop:epsilon-cover} to $\nD\rtimes_{\tau^0}\mathbb F$.  Its ideal equality is
\[
 \nD=\sum_{\omega(g)=\varepsilon}D_g^0.
\]
If the ideal equality holds, each local unit \(1_B\) belongs to a
finite sum of domains \(D_g^0\) with
\(\omega(g)=\varepsilon\).  Discarding the zero ideals, we may
write each remaining \(g\) in reduced form as
\(g=\beta\alpha^{-1}\).  Its range is
\(W_g=\cyl{\alpha}{\beta}\), and
\(|\beta|-|\alpha|=\varepsilon\).  Now, if \(B\) were not contained in the union of the corresponding
sets \(\cyl{\alpha}{\beta}\), we could choose a point \(x\in B\) outside
that union.  Every term in the decomposition of \(1_B\) would then vanish
at \(x\), whereas \(1_B(x)=1\), contradicting the equality.  Thus these
sets form the finite cover required in \textup{(ii)}.

Conversely, suppose that the covers in \textup{(ii)} exist.  The
words \(\beta_i\alpha_i^{-1}\) need not be reduced.  Let \(g_i\) be
the reduced group element represented by this word.  Cancelling
the maximal common suffix of \(\alpha_i\) and \(\beta_i\) in the
set-theoretic partial action gives
\[
 \cyl{\alpha_i}{\beta_i}\subseteq W_{g_i},
 \qquad
 \omega(g_i)=|\beta_i|-|\alpha_i|=\varepsilon.
\]
Consequently,
\[
 1_{\cyl{\alpha_i}{\beta_i}}\in D_{g_i}^0.
\]
By disjointising the finite cover inside \(\B\) we can express \(1_B\)
as a finite sum of elements belonging to domains of
\(\omega\)-degree \(\varepsilon\).  Since the \(1_B\)'s generate
\(\nD\), the required ideal equality follows.

\end{proof}

\begin{definition}[Finite right extensions]\label{def:fre}
For \(\gamma\in\LX\), set
\[
 \Ext(\gamma)
 =
 \{\,a\in\mathcal A:\gamma a\in\LX\,\}
 =
 \{\,a\in\revision{\mathcal A_X}:
       \fol{\gamma}\cap\cylinder{a}\neq\varnothing\,\}.
\]
We say that \(X\) has the \emph{finite right-extension property},
abbreviated \((\mathrm{FRE})\), if
\[
 |\Ext(\gamma)|<\infty
 \qquad
 \text{for every }\gamma\in\LX\setminus\{\varnothing\}.
\]
No finiteness is required for
\(\Ext(\varnothing)=\mathcal A_X\).
\end{definition}

\begin{definition}[Boolean-local Condition \((Y)\)]
\label{def:boolean-local-Y}
We say that \(X\) satisfies \emph{Boolean-local Condition~\((Y)\)},
abbreviated \((Y_{\B})\), if for every \(B\in\B\) there are finitely
many pairs \((\alpha_i,\beta_i)\in\LX^2\) such that
\[
 |\alpha_i|=|\beta_i|+1
 \quad\text{and}\quad
 B\subseteq\bigcup_i\cyl{\alpha_i}{\beta_i}.
\]
Equivalently, for every \(x\in B\), one of the finitely many
factorisations \(x=\beta_i y\) satisfies \(\alpha_i y\in X\).
\end{definition}

\begin{remark}\label{rem:test-local-Y}
It is enough in Definition~\ref{def:boolean-local-Y} to verify the
condition for
\[
 B=\cylinder{a}\quad(a\in\mathcal A_X)
 \qquad\text{and}\qquad
 B=\fol{\gamma}\quad
 (\gamma\in\LX\setminus\{\varnothing\}).
\]
Indeed, each basic generator \(\cyl{\mu}{\nu}\) of \(\B\) is either
\(\fol{\mu}\), when \(\nu=\varnothing\), or is contained in
\(\cylinder{\nu_1}\), when \(\nu\neq\varnothing\).  Every element of
\(\B\) is contained in a finite union of basic generators.

The condition \((Y_{\B})\) implies the pointwise
Condition~\((Y)\), which requires that for every \(x\in X\)
there exist \(n\geq 0\) and \(\alpha\in\mathcal L_X\) with
\(|\alpha|=n+1\) such that \(\alpha\sigma^n(x)\in X\).
Indeed, every \(x\in X\) lies in \(\cylinder{x_0}\).
Moreover, \((Y_{\B})\) provides a witness-depth bound on each
\(B\in\B\), namely the maximum of the finitely many
\(|\beta_i|\), although this bound may depend on \(B\).
\end{remark}

\begin{lemma}\label{lem:positive-local-cover} The degree \(\varepsilon=-1\) local-cover condition in
Proposition~\ref{prop:local-covers} is equivalent to
Boolean-local Condition~\((Y_{\mathcal B})\). Moreover,
the degree \(\varepsilon=1\) local-cover condition in
Proposition~\ref{prop:local-covers} is equivalent to
\((\mathrm{FRE})\).
\end{lemma}

\begin{proof}
The first statement is straightforward. We prove the second.

Assume the degree \(\varepsilon=1\) local-cover condition and fix a nonempty
\(\gamma\in\LX\).  Apply it to
\(B=\fol{\gamma}\).  Each set
\(\cyl{\alpha_i}{\beta_i}\) in the resulting cover satisfies
\(|\beta_i|=|\alpha_i|+1\), so \(\beta_i\neq\varnothing\), and every
point in that set begins with the first letter of \(\beta_i\).
If \(a\in\Ext(\gamma)\), then some point of
\(\fol{\gamma}\) begins with \(a\).  Thus \(a\) belongs to the finite
set of first letters of the \(\beta_i\)'s.  Hence
\(\Ext(\gamma)\) is finite.

Conversely, assume \((\mathrm{FRE})\).  A basic generator
\(\cyl{\mu}{\nu}\) with \(\nu\neq\varnothing\) is covered by the
single degree-\(1\) range
\(\cylinder{\nu_1}=\cyl{\varnothing}{\nu_1}\).  If
\(\nu=\varnothing\), then \(\mu\neq\varnothing\) and
\[
 \fol{\mu}
 \subseteq
 \bigcup_{a\in\Ext(\mu)}\cylinder{a},
\]
which is a finite union of degree-\(1\) ranges.  Since every
\(B\in\B\) is contained in a finite union of basic generators, the
degree-\(1\) local-cover condition follows.
\end{proof}

\medskip
The positive and negative degrees now have separate dynamical
meanings.  The positive cover controls how many symbols may follow a
fixed nonempty word, while the negative cover supplies predecessor
words.  Their combination gives the local characterisation.

\begin{theorem}[Possibly nonunital subshift algebra]
\label{thm:nonunital-subshift}
Let \(X\) be a nonempty one-sided subshift over an arbitrary
alphabet. The following are equivalent:
\begin{enumerate}
\item[\textup{(i)}]
the canonical \(\mathbb Z\)-grading on \(\nA\) is strong;

\item[\textup{(ii)}]
every \(B\in\B\) admits both a finite degree-\(1\) cover
and a finite degree-\(-1\) cover;

\item[\textup{(iii)}]
\(X\) satisfies \((\mathrm{FRE})\) and
Boolean-local Condition~\((Y_{\B})\).
\end{enumerate}
\end{theorem}

\begin{proof}
By Theorem~\ref{thm:general}, strongness is equivalent to
\[
 \nD=\sum_{\omega(g)=1}D_g^0
 \qquad\text{and}\qquad
 \nD=\sum_{\omega(g)=-1}D_g^0.
\]
Proposition~\ref{prop:local-covers} translates these identities into
the two covers in \textup{(ii)}.  By
Lemma~\ref{lem:positive-local-cover}, the positive cover is precisely
\((\mathrm{FRE})\), while the negative cover is exactly
\((Y_{\B})\) by Definition~\ref{def:boolean-local-Y}.
\end{proof}

The point of Theorem~\ref{thm:nonunital-subshift} is that neither the
alphabet nor the witness depth must be globally bounded.  Only the
portion of the shift selected by a Boolean local unit is required to
have finitely many witnesses.  The following example makes this
distinction concrete.

\begin{example}[A strongly graded nonunital subshift algebra]
\label{ex:nonunital-strong}
Let \(\mathcal A\) be infinite and
\[
 X=\{a^\infty:a\in\mathcal A\}.
\]
Then \(\B\) is the generalised Boolean algebra of finite subsets of
\(X\), so \(\nA\) is nonunital. Every nonempty word in the language
has the form \(a^k\) and has the unique right extension \(a\);
therefore \((\mathrm{FRE})\) holds. Moreover,
\[
 \{a^\infty\}=\fol{a}=\cyl{a}{\varnothing}
\]
is itself a degree-\(-1\) range. Hence every finite
\(B\in\B\) has a finite degree-\(-1\) cover, and
Theorem~\ref{thm:nonunital-subshift} shows that \(\nA\) is strongly
graded. In fact,
\[
 \nA\cong\bigoplus_{a\in\mathcal A}R[t,t^{-1}]
\]
with the direct-sum grading. In contrast, as we will see in
Theorem~\ref{thm:subshift}, \(\tA\) is not strongly graded,
since its effective alphabet is infinite.
\end{example}

\subsection{The unital algebra}

In this section we focus on the unital algebra. Adjoining the global unit replaces the family of local covers by two
finite covers of all of \(X\).  The degree-\(1\) cover will force the
effective alphabet to be finite; the degree-\(-1\) cover will \revision{then} become
a uniform predecessor condition.

\begin{proposition}[The two global finite-cover conditions]
\label{prop:subshift-covers}
For \(\varepsilon\in\{1,-1\}\), the following are equivalent:
\begin{enumerate}
\item[\textup{(i)}]
$
 1\in\tA_\varepsilon\tA_{-\varepsilon};
$

\item[\textup{(ii)}]
there are finitely many pairs
\((\alpha_i,\beta_i)\in\mathcal L_X^2\) such that
\[
 |\beta_i|-|\alpha_i|=\varepsilon
 \quad\text{and}\quad
 X=\bigcup_i\cyl{\alpha_i}{\beta_i}.
\]
\end{enumerate}
\end{proposition}

\begin{proof}
Suppose that \textup{(i)} holds. Since
\(\tA_\varepsilon\tA_{-\varepsilon}\) is an ideal of
\(\tA_0\) containing the identity, it equals \(\tA_0\).
By Proposition~\ref{prop:epsilon-cover},
\[
 \tD=\sum_{\omega(g)=\varepsilon}D_g.
\]
Writing \(1_X\) as a finite sum of elements of these ideals,
we obtain a finite cover of \(X\) by the corresponding
nonempty ranges. Writing each associated group element in
reduced form as \(g=\beta\alpha^{-1}\), we obtain
\textup{(ii)}.

Conversely, suppose that \textup{(ii)} holds.
Disjointise the finite cover into sets
\[
 V_i
 =
 \cyl{\alpha_i}{\beta_i}
 \setminus
 \bigcup_{j<i}\cyl{\alpha_j}{\beta_j}.
\]
Then \eqref{eq:subshift-projection} gives
\[
 p_{V_i}
 =
 \bigl(p_{V_i}s_{\beta_i}s_{\alpha_i}^*\bigr)
 \bigl(s_{\alpha_i}s_{\beta_i}^*\bigr)
 \in\tA_\varepsilon\tA_{-\varepsilon}.
\]
Summing over the resulting disjoint partition of \(X\) gives
\(1=p_X\in\tA_\varepsilon\tA_{-\varepsilon}\).
\end{proof}

The preceding proposition expresses the negative global cover in
terms of finitely many words.  The next result \revision{relates bounded
witness depth to eventual surjectivity} without any finiteness assumption on the
alphabet.

\begin{definition}[Bounded Condition \((Y)\)]\label{def:bounded-Y}
We say that \(X\) satisfies bounded Condition~\((Y)\), abbreviated
\((\mathrm{BY})\), if there is \(N\geq0\) such that for every
\(x\in X\) there are \(k\in\{0,\ldots,N\}\) and
\(\alpha\in\mathcal L_{k+1}(X)\) satisfying
\[
 \alpha\,\sigma^k(x)\in X.
\]
Equivalently,
\begin{equation}\label{eq:bounded-cover}
 X=
 \bigcup_{k=0}^{N}
 \ \bigcup_{\substack{\beta\in\mathcal L_k(X)\\
                      \alpha\in\mathcal L_{k+1}(X)}}
 \beta(\fol{\alpha}\cap\fol{\beta}).
\end{equation}
\end{definition}

\begin{definition}[Eventual surjectivity]\label{def:eventual-surjectivity}
Following the terminology in
\cite[Definition~4.1]{Shultz}, we say that the shift on \(X\) is
\emph{eventually surjective} if
\[
 \sigma^N(X)=\sigma^{N+1}(X)
\]
for some \(N\geq0\).  In this case \(\sigma^N(X)\) is called the
\emph{eventual range}.
\end{definition}

\begin{proposition}[Bounded Condition \((Y)\) and eventual
surjectivity]\label{prop:BY-eventual}
Let \(X\) be a one-sided subshift over an arbitrary alphabet.  For
each \(N\geq0\), bounded Condition~\((Y)\) holds with bound \(N\) if
and only if
\[
 \sigma^N(X)=\sigma^{N+1}(X).
\]
Consequently, \(X\) satisfies \((\mathrm{BY})\) if and only if its
shift is eventually surjective, and the least witness bound equals
the least stabilisation index.
\end{proposition}

\begin{proof}
Suppose first that \((\mathrm{BY})\) holds with bound \(N\), and take
\(x\in X\).  Choose \(k\leq N\) and
\(\alpha\in\mathcal L_{k+1}(X)\) such that
\[
 y=\alpha\sigma^k(x)\in X.
\]
Since \(\sigma^{k+1}(y)=\sigma^k(x)\), applying
\(\sigma^{N-k}\) gives
$
 \sigma^{N+1}(y)=\sigma^N(x).
$
Thus \(\sigma^N(X)\subseteq\sigma^{N+1}(X)\).  The reverse inclusion
follows from \(\sigma(X)\subseteq X\).

Conversely, suppose
\(\sigma^N(X)=\sigma^{N+1}(X)\).  Given \(x\in X\), choose \(y\in X\)
such that
\[
 \sigma^{N+1}(y)=\sigma^N(x).
\]
If \(\alpha\) is the initial word of \(y\) of length \(N+1\), then
$
 y=\alpha\sigma^N(x)\in X.
$
This is a Condition~\((Y)\) witness at depth \(N\).  The two
implications use the same integer \(N\), which proves the final
assertion.
\end{proof}

\revision{When \(\mathcal A_X\) is finite and the shift is eventually surjective,}
Proposition~\ref{prop:BY-eventual}
\revision{shows that the least possible value of \(\max_i|\beta_i|\)
in a finite degree-\(-1\) cover of \(X\)} is exactly the dynamical stabilisation time.  Combining
this observation with the positive finite cover gives the global
characterisation.

\begin{theorem}[Subshift characterisation]\label{thm:subshift}
Let \(X\) be a nonempty one-sided subshift over an arbitrary alphabet.
The following are equivalent:
\begin{enumerate}
\item[\textup{(i)}]
the canonical \(\mathbb Z\)-grading on
\(\widetilde{\mathcal A}_R(X)\) is strong;

\item[\textup{(ii)}]
there are two finite covers
\[
 X=\bigcup_{i=1}^p\cyl{\alpha_i}{\beta_i},
 \qquad |\beta_i|=|\alpha_i|+1,
\]
and
\[
 X=\bigcup_{j=1}^q\cyl{\mu_j}{\nu_j},
 \qquad |\mu_j|=|\nu_j|+1;
\]

\item[\textup{(iii)}]
\(\mathcal A_X\) is finite and \(X\) satisfies bounded
Condition~\((Y)\);

\item[\textup{(iv)}]
\(\mathcal A_X\) is finite and the shift on \(X\) is eventually
surjective.
\end{enumerate}
\end{theorem}

\begin{proof}
Theorem~\ref{thm:general}, or equivalently
Proposition~\ref{prop:subshift-covers} in the two signs, gives
\(\textup{(i)}\Longleftrightarrow\textup{(ii)}\).

Suppose the first cover in \textup{(ii)} holds.  Each \(\beta_i\) is
nonempty, and every element of
\(\cyl{\alpha_i}{\beta_i}\) starts with the first symbol of
\(\beta_i\).  Shift invariance then shows that the effective alphabet
is contained in a finite set.  Conversely, if \(\mathcal A_X\) is
finite, then
\[
 X=\bigcup_{a\in\mathcal A_X}\cylinder{a}
  =\bigcup_{a\in\mathcal A_X}\cyl{\varnothing}{a},
\]
which is the first cover.

Suppose the second cover in \textup{(ii)} holds and put
$
 N=\max_j|\nu_j|.
$
If \(x=\nu_jy\in\cyl{\mu_j}{\nu_j}\), then
\[
 y=\sigma^{|\nu_j|}(x),
 \qquad
 \mu_jy\in X,
 \qquad
 |\mu_j|=|\nu_j|+1.
\]
Thus \(X\) satisfies \((\mathrm{BY})\).

Conversely, suppose that \(\mathcal A_X\) is finite and
\((\mathrm{BY})\) holds with bound \(N\).  For \(x\in X\), choose
\(k\leq N\) and \(\alpha\in\mathcal L_{k+1}(X)\) as in
Definition~\ref{def:bounded-Y}, and let \(\beta\) be the initial word
of \(x\) of length \(k\).  Then
\[
 x\in\cyl{\alpha}{\beta},
 \qquad |\alpha|=|\beta|+1.
\]
There are only finitely many possible pairs \((\alpha,\beta)\) of
these bounded lengths over the finite alphabet \(\mathcal A_X\).
They give the second finite cover.  This proves
\(\textup{(ii)}\Longleftrightarrow\textup{(iii)}\).
Finally,
\(\textup{(iii)}\Longleftrightarrow\textup{(iv)}\) follows from
Proposition~\ref{prop:BY-eventual}.
\end{proof}

Theorem~\ref{thm:subshift} separates the global obstruction into two
independent pieces: finiteness of the effective alphabet and
stabilisation of the image chain.  Once the chain stabilises, the
remaining dynamics lives on a surjective subsystem.

\begin{corollary}[Comparison of the two subshift algebras]
\label{cor:comparison-two-algebras}
If \(\nA\) is unital, then \(\nA=\tA\), and the equivalent
conditions of Theorems~\ref{thm:nonunital-subshift} and
\ref{thm:subshift} coincide.  In particular, if
\(\mathcal A_X\) is finite, then
\[
 \mathcal A_R(X)=\widetilde{\mathcal A}_R(X)
 \text{ is strongly graded}
 \quad\Longleftrightarrow\quad
 X\text{ is eventually surjective}.
\]
If \(\nA\) is genuinely nonunital, then \(\tA\) is not strongly
graded.
\end{corollary}

\begin{proof}
The first assertion follows from
\cite[Proposition~4.8]{BoavaCastroGoncalvesVanWyk}, and the displayed
equivalence then follows from Theorem~\ref{thm:subshift}.  For the
last assertion,
if \(\tA\) were strongly graded, then
Theorem~\ref{thm:subshift} would make \(\mathcal A_X\) finite.  But
then
\[
 X=\bigcup_{a\in\mathcal A_X}\cylinder{a}\in\B,
\]
so \(\nA\) would be unital, a contradiction.
\end{proof}

\begin{remark}\label{rem:pointwise-not-enough}
Ordinary pointwise Condition~\((Y)\) only requires that for every
\(x\in X\) there exist some \(k\geq0\) and some word
\(\alpha\) of length \(k+1\) such that
\(\alpha\sigma^k(x)\in X\).  It is necessary, but it is not sufficient,
for strong grading of either subshift algebra.  For \(\nA\), one
needs a finite witness family on every Boolean local unit; for
\(\tA\), one needs one finite family on all of \(X\).  The obstruction
is not alphabet size alone: even over a finite alphabet, the required
witness depth \(k\) may be unbounded.  Equivalently, the sets
\(\cyl{\alpha}{\beta}\) in the resulting pointwise cover need not
admit a finite subcover, since they need not be open in the ordinary
product topology.  By Proposition~\ref{prop:BY-eventual}, the same
obstruction says that the descending image chain need not stabilise.
\end{remark}

\begin{example}[Pointwise \((Y)\) without eventual surjectivity]
\label{ex:unbounded-Y}
Let \(\mathcal A=\{0,1,2\}\).  For \(n\geq1\), set
\[
 t_n=(10^n)^\infty,
 \qquad
 x_n=2^nt_n,
\]
and define
\[
 X=
 \overline{
 \bigcup_{n\geq1}\{\sigma^j(x_n):j\geq0\}
 }
 \subseteq\mathcal A^{\mathbb N}.
\]
Besides the displayed orbit points, the closure adds
\[
 2^\infty,\quad 0^\infty,\quad
 2^j10^\infty,\quad 0^q10^\infty
 \qquad(j,q\geq0).
\]

Every point satisfies pointwise Condition~\((Y)\).  Periodic points
have a predecessor on their periodic orbit; the points
\(2^jt_n\) with \(j<n\) can be preceded by \(2\); and
\[
 (10^n)\sigma^n(x_n)=t_n\in X.
\]
The added limit points can be preceded by \(2\) or \(0\), as
appropriate.

However, \(x_n\) has no witness at depth \(k<n\).  Indeed,
\[
 \sigma^k(x_n)=2^{n-k}t_n.
\]
Any point of \(X\) obtained by attaching a finite prefix to this
exact tail must be \(2^\ell t_n\).  A replacement prefix of length
\(k+1\) would therefore have to be \(2^{k+1}\), producing
\(2^{n+1}t_n\), which is not in \(X\).  Thus the least witness depth
for \(x_n\) is \(n\).  Hence \(X\) satisfies ordinary Condition~\((Y)\)
but not \((\mathrm{BY})\), or equivalently, the image chain
\(\{\sigma^k(X)\}_{k\geq0}\) does not stabilise.  Since the alphabet
is finite, \(\nA=\tA\), and neither algebra is strongly graded.
\end{example}

\section{Ultragraph recovery and compatibility with edge shifts}

Let \(\mathcal G=(G^0,\mathcal G^1,r,s)\) be an ultragraph.  Recall
that \(\mathcal G\) is row-finite when every edge range \(r(e)\) is
finite and no vertex is an infinite emitter.  It satisfies
Condition~\((Y)\) if, for every infinite path
\(x=e_1e_2\cdots\), there are \(k\geq0\) and a finite path
\(\alpha\) of length \(k+1\) such that
$
 s(e_{k+1})\in r(\alpha);
$
equivalently, \(\alpha\sigma^k(x)\) is again an infinite ultragraph
path.

\begin{corollary}[Ultragraph recovery]\label{cor:ultragraph}
Let \(R\) be a nonzero commutative unital ring. Then
$
 L_R(\mathcal G)\text{ is strongly \(\mathbb Z\)-graded}
$
if and only if
$
 \mathcal G\text{ is row-finite, has no sinks, and satisfies
 Condition~\((Y)\)}.
$
\end{corollary}

\begin{proof}
This is precisely
\cite[Theorem~3.9]{GoncalvesRoyerGradings}.
\end{proof}

The two combinatorial conditions in Corollary~\ref{cor:ultragraph}
\revision{are jointly equivalent} to the two ideal equalities in
Theorem~\ref{thm:general}. Indeed, under the partial skew group ring
realisation
\[
 L_R(\mathcal G)
 \cong
 D_{\mathcal G}\rtimes\mathbb F(\mathcal G^1)
\]
established in \cite{GoncalvesRoyerUltraPS}, the degree-\(1\)
condition corresponds to the finiteness of all edge ranges and
the requirement that every vertex emit a finite nonzero number of
edges. \revision{Under these hypotheses,} the degree-\(-1\) condition corresponds to
Condition~\((Y)\). As in the case of subshift algebras, the two
degrees thus capture distinct combinatorial properties.

Since directed graphs are precisely the ultragraphs whose edge
ranges are singletons, Corollary~\ref{cor:ultragraph} also recovers
the characterisation of strong grading for Leavitt path algebras
of directed graphs obtained in
\cite[Theorem~1.3]{LundstromOinert}.

We conclude this section by showing that, whenever an ultragraph
algebra admits a realisation as a subshift algebra, the
characterisation in Corollary~\ref{cor:ultragraph} agrees with
the corresponding characterisations for subshift algebras.

\begin{proposition}[Compatibility with the edge-shift realisation]
\label{prop:ultragraph-subshift-compatibility}
Suppose that every vertex of \(\mathcal G\) is regular, let
\(X_{\mathcal G}\) be its one-sided edge shift, and let
\(\mathcal B_{\mathcal G}\) be the generalised Boolean algebra of
\(X_{\mathcal G}\).  Then
\[
 L_R(\mathcal G)\cong_{\mathrm{gr}}\mathcal A_R(X_{\mathcal G}),
\]
and the following are equivalent:
\begin{enumerate}
\item[\textup{(i)}]
\(L_R(\mathcal G)\) is strongly graded;

\item[\textup{(ii)}]
\(\mathcal G\) has finite edge ranges and satisfies ultragraph
Condition~\((Y)\);

\item[\textup{(iii)}]
\(X_{\mathcal G}\) satisfies \((\mathrm{FRE})\) and
\((Y_{\mathcal B_{\mathcal G}})\);

\item[\textup{(iv)}]
\(\mathcal A_R(X_{\mathcal G})\) is strongly graded.
\end{enumerate}
\end{proposition}

\begin{proof}
The isomorphism in
\cite[Proposition~4.18]{BoavaCastroGoncalvesVanWyk}
preserves the canonical gradings by its action on the generators.
Thus \textup{(i)} and \textup{(iv)} are equivalent.

Since every vertex is regular, the equivalence of
\textup{(i)} and \textup{(ii)} follows from
Corollary~\ref{cor:ultragraph}. Finally, the equivalence
of \textup{(iii)} and \textup{(iv)} follows from
Theorem~\ref{thm:nonunital-subshift}.
\end{proof}

\begin{corollary}[Compatibility in the unital case]
\label{cor:ultragraph-unital-compatibility}
Under the hypotheses of
Proposition~\ref{prop:ultragraph-subshift-compatibility}, suppose that
\(L_R(\mathcal G)\), or equivalently
\(\mathcal A_R(X_{\mathcal G})\), is unital.  Then the following are
equivalent:
\begin{enumerate}
\item[\textup{(i)}]
\(L_R(\mathcal G)\) is strongly graded;

\item[\textup{(ii)}]
\(\mathcal G^1\) is finite and \(X_{\mathcal G}\) is eventually
surjective;

\item[\textup{(iii)}]
\(\widetilde{\mathcal A}_R(X_{\mathcal G})\) is strongly graded.
\end{enumerate}
\end{corollary}

\begin{proof}
The graded isomorphism in
Proposition~\ref{prop:ultragraph-subshift-compatibility} and unitality
give
\[
 L_R(\mathcal G)
 \cong_{\mathrm{gr}}
 \mathcal A_R(X_{\mathcal G})
 =
 \widetilde{\mathcal A}_R(X_{\mathcal G})
\]
by \cite[Proposition~4.8]{BoavaCastroGoncalvesVanWyk}.  Hence
\textup{(i)} and \textup{(iii)} are equivalent.  The effective
alphabet of \(X_{\mathcal G}\) is \(\mathcal G^1\), so the equivalence
of \textup{(ii)} and \textup{(iii)} is
Theorem~\ref{thm:subshift}.
\end{proof}

\section{Consequences for conjugacy and the socle}
\label{sec:conjugacy-socle}

The two characterisations above lead to different invariance
statements.  The global condition is visible in the product-topology
dynamics, whereas the local Boolean condition is tied to the OTW
compactification and to the algebra itself.  This section makes that
distinction precise and then compares the ambient algebra with its
socle.

\subsection{Product-topology and OTW conjugacy}

We first consider conjugacy for the ordinary product topology.  Thus,
if \(X\) and \(Y\) are subshifts, possibly over different alphabets,
a \emph{product-topology conjugacy} is a homeomorphism
\(h:X\to Y\) for the product topologies such that
\[
 h\circ\sigma_X=\sigma_Y\circ h.
\]

\begin{proposition}[Product conjugacy and the unital algebra]
\label{prop:product-conjugacy-unital}
Let \(X\) and \(Y\) be product-topology conjugate one-sided
subshifts. Then
$
 \widetilde{\mathcal A}_R(X)$ is strongly graded if and only if
 $\widetilde{\mathcal A}_R(Y)$ is strongly graded.
Moreover, when these conditions hold, the least eventual-surjectivity
index is the same for \(X\) and \(Y\).
\end{proposition}

\begin{proof}
For every \(n\geq0\), shift commutation and surjectivity of \(h\)
give
\[
 h\bigl(\sigma_X^n(X)\bigr)=\sigma_Y^n(Y).
\]
Hence
\[
 \sigma_X^N(X)=\sigma_X^{N+1}(X)
 \quad\Longleftrightarrow\quad
 \sigma_Y^N(Y)=\sigma_Y^{N+1}(Y)
\]
for every \(N\).

It remains to check the alphabet condition in
Theorem~\ref{thm:subshift}.  Since a subshift is shift invariant,
its effective alphabet is its first-coordinate projection.  Thus
\(\mathcal A_X\) is finite if and only if \(X\) is compact in the
product topology: one implication follows because a closed subshift
over a finite effective alphabet is compact, and the other because
the continuous first-coordinate image of a compact space is a compact
subset of a discrete alphabet and hence is finite.  Product
conjugacy preserves compactness.  The result now follows from
Theorem~\ref{thm:subshift}.
\end{proof}

For finite alphabets the two subshift algebras coincide, so
Proposition~\ref{prop:product-conjugacy-unital} also applies to
\(\mathcal A_R(X)\).  This fails for the \revision{possibly} nonunital algebra
over infinite alphabets.

\begin{example}[An infinite out-splitting]
\label{ex:product-conjugacy-nonunital}
Let
\[
 \mathcal C=\{a\}\cup\{b_n:n\geq1\},
 \qquad
 \mathcal D=\{c_n,d_n:n\geq1\},
\]
and define
\[
 X=\{b_n^\infty,\,ab_n^\infty:n\geq1\}\subseteq\mathcal C^{\mathbb N},
\]
\[
 Y=\{c_n^\infty,\,d_nc_n^\infty:n\geq1\}
   \subseteq\mathcal D^{\mathbb N}.
\]
These are closed shift-invariant subsets.  Each is discrete in its
product topology, and the bijection
\[
 h(b_n^\infty)=c_n^\infty,
 \qquad
 h(ab_n^\infty)=d_nc_n^\infty
\]
is shift commuting.  It is therefore a product-topology conjugacy.

The shift \(X\) fails \((\mathrm{FRE})\), since
\[
 \operatorname{Ext}_1(a)=\{b_n:n\geq1\}.
\]
Consequently, \(\mathcal A_R(X)\) is not strongly graded.  On the
other hand, every nonempty word in \(\mathcal L_Y\) has a unique
right extension.  Every nonempty set \(\cyl{\alpha}{\beta}\) in \(Y\)
with \((\alpha,\beta)\neq(\varnothing,\varnothing)\) is a
singleton, so \(\mathcal B_Y\) is the generalised Boolean algebra of
finite subsets of \(Y\).  Its singletons have degree-\(-1\) covers:
\[
 \{c_n^\infty\}=C(c_n,\varnothing),
 \qquad
 \{d_nc_n^\infty\}=C(c_nc_n,d_n).
\]
Thus \(Y\) satisfies \((\mathrm{FRE})\) and
\((Y_{\mathcal B_Y})\), and
\(\mathcal A_R(Y)\) is strongly graded by
Theorem~\ref{thm:nonunital-subshift}.

Dynamically, \(Y\) is obtained by splitting the occurrence of the
common initial symbol \(a\) in \(X\) into the symbols \(d_n\)
according to its follower \(b_n\).  The example is therefore an
infinite out-splitting.  It shows that ordinary product conjugacy
does not preserve strong grading of the possibly nonunital subshift
algebra.
\end{example}

The positive OTW result uses the following intrinsic description of
the \revision{possibly} nonunital algebra inside the unital one.

\begin{lemma}[The canonical nonunital part]
\label{lem:canonical-nonunital-part}
For every subshift \(X\),
\[
 \mathcal A_R(X)
 =
 \operatorname{alg}_R\!\left(
   \bigcup_{n\neq0}\widetilde{\mathcal A}_R(X)_n
 \right),
\]
where the right-hand side denotes the not necessarily unital
\(R\)-subalgebra generated by all homogeneous components of nonzero degree.
Consequently, every graded isomorphism
\[
 \Phi:\widetilde{\mathcal A}_R(X)
       \longrightarrow
       \widetilde{\mathcal A}_R(Y)
\]
restricts to a graded isomorphism
\[
 \mathcal A_R(X)\longrightarrow\mathcal A_R(Y).
\]
\end{lemma}

\begin{proof}
By \cite[Proposition~4.3(ii)]{BoavaCastroGoncalvesVanWyk},
\(\mathcal A_R(X)\) is generated by the elements \(s_a,s_a^*\),
which have degrees \(1\) and \(-1\).  This gives one inclusion.

For the other, recall that \(\mathcal U\) is the Boolean unitisation
of \(\mathcal B\).  Thus each \(A\in\mathcal U\) either belongs to
\(\mathcal B\) or has the form \(X\setminus B\) with
\(B\in\mathcal B\).  A nonzero-degree homogeneous component of the
unital algebra is spanned by elements
\[
 s_\alpha p_A s_\beta^*,
 \qquad |\alpha|-|\beta|\neq0.
\]
If \(A\in\mathcal B\), this element belongs to
\(\mathcal A_R(X)\).  If \(A=X\setminus B\), then
\[
 s_\alpha p_A s_\beta^*
 =
 s_\alpha s_\beta^*
 -
 s_\alpha p_Bs_\beta^*,
\]
and both terms on the right belong to \(\mathcal A_R(X)\); here at
least one of \(\alpha,\beta\) is nonempty.  Therefore every
homogeneous component of nonzero degree is contained in \(\mathcal A_R(X)\).
The final assertion follows immediately from the intrinsic
description.
\end{proof}

\begin{theorem}[OTW conjugacy invariance]
\label{thm:OTW-strong-invariance}
Suppose that the OTW subshifts associated with \(X\) and \(Y\) are
conjugate.  Then, for every nonzero commutative unital ring \(R\),
$
 \widetilde{\mathcal A}_R(X)$ is strongly graded if and only if
 $\widetilde{\mathcal A}_R(Y)$ is strongly graded,
and
$
 \mathcal{A}_R(X)$ is strongly graded if and only if
 $\mathcal{A}_R(Y)$ is strongly graded.
\end{theorem}

\begin{proof}
Apply
\cite[Theorem~7.6, implication \textup{(i)}\(\Rightarrow\)\textup{(v)}]
{BoavaCastroGoncalvesVanWyk}
with the indecomposable coefficient ring \(\mathbb Z\).  The OTW
conjugacy induces a diagonal-preserving graded isomorphism
\[
 \widetilde{\mathcal A}_{\mathbb Z}(X)
 \cong_{\mathrm{gr}}
 \widetilde{\mathcal A}_{\mathbb Z}(Y).
\]
By Lemma~\ref{lem:canonical-nonunital-part}, it restricts to
\[
 \mathcal A_{\mathbb Z}(X)
 \cong_{\mathrm{gr}}
 \mathcal A_{\mathbb Z}(Y).
\]
Strong grading is preserved by graded isomorphisms.  Finally, the
characterisations in Theorems~\ref{thm:subshift} and
\ref{thm:nonunital-subshift} are independent of the coefficient
ring.  Hence the two equivalences hold for every \(R\).
\end{proof}

\begin{corollary}\label{cor:nonextendable-conjugacy}
The product-topology conjugacy in
Example~\ref{ex:product-conjugacy-nonunital} does not extend to
an OTW conjugacy between the associated OTW subshifts.
\end{corollary}

\begin{proof}
By Example~\ref{ex:product-conjugacy-nonunital},
\(\mathcal A_R(Y)\) is strongly graded, whereas
\(\mathcal A_R(X)\) is not. Since OTW conjugacy preserves strong
grading of the \revision{possibly} nonunital subshift algebras by
Theorem~\ref{thm:OTW-strong-invariance}, the result follows.
\end{proof}

\subsection{Strong grading and the socle}

Assume throughout this subsection that \(K\) is a field.  Let \(W_X\)
be the irrational locus from \cite[Definition~3.4]
{GoncalvesRoyerSocle}; explicitly, it consists of the points \(q\in X\)
such that \(\{q\}\in\mathcal U\) and
\[
 q\neq\alpha\beta^\infty
 \quad\text{for all }\alpha\in\mathcal L_X,\quad
 \beta\in\mathcal L_X\setminus\{\varnothing\}.
\]
By \cite[Propositions~5.10 and~5.12]{GoncalvesRoyerSocle},
\begin{equation}\label{eq:socle-criterion}
 \operatorname{Soc}\bigl(\widetilde{\mathcal A}_K(X)\bigr)
 \text{ is strongly graded}
 \quad\Longleftrightarrow\quad
 \forall q\in W_X\ \exists n\geq0:
 \sigma^{-(n+1)}\bigl(\sigma^n(q)\bigr)\neq\varnothing.
\end{equation}
The socle is equipped here with its natural grading, as in
\cite[Corollary~4.3]{GoncalvesRoyerSocle}.

\begin{corollary}[Strong grading passes to the socle]
\label{cor:strong-socle}
If either \(\widetilde{\mathcal A}_K(X)\) or
\(\mathcal A_K(X)\) is strongly graded, then
$
 \operatorname{Soc}\bigl(\widetilde{\mathcal A}_K(X)\bigr)
$
is strongly graded.
\end{corollary}

\begin{proof}
Suppose first that \(\widetilde{\mathcal A}_K(X)\) is strongly
graded.  By Theorem~\ref{thm:subshift}, there is \(N\geq0\) such that
\[
 \sigma^N(X)=\sigma^{N+1}(X).
\]
For each \(q\in W_X\), choose \(y\in X\) satisfying
\[
 \sigma^{N+1}(y)=\sigma^N(q).
\]
This verifies the right-hand side of
\eqref{eq:socle-criterion} with \(n=N\).

Now suppose that \(\mathcal A_K(X)\) is strongly graded.
Theorem~\ref{thm:nonunital-subshift} gives
\((Y_{\mathcal B})\), which implies ordinary pointwise
Condition~\((Y)\) by Remark~\ref{rem:test-local-Y}.  Thus, for
\(q\in W_X\), there exist \(n\geq0\) and a word \(\alpha\) of length
\(n+1\) such that
\[
 \alpha\sigma^n(q)\in X.
\]
It follows that
\[
 \alpha\sigma^n(q)
 \in\sigma^{-(n+1)}\bigl(\sigma^n(q)\bigr),
\]
so \eqref{eq:socle-criterion} again applies.
\end{proof}

\revision{In general, a} graded ideal of a strongly graded
ring need not itself be strongly graded.  The converse
\revision{of Corollary~\ref{cor:strong-socle}} is false for
the unital subshift algebra.  Indeed,
\cite[Example~5.17]{GoncalvesRoyerSocle} considers
\[
 X=\{\,(k+j)_{j\geq1}:k\in\mathbb Z\,\}
 \subseteq\mathbb Z^{\mathbb N}.
\]
Its socle is strongly graded by
\cite[Proposition~5.10]{GoncalvesRoyerSocle}, whereas its effective
alphabet is infinite.  Hence
\(\widetilde{\mathcal A}_K(X)\) is not strongly graded by
Theorem~\ref{thm:subshift}.

In fact, the converse also fails for both algebras
simultaneously. In Example~\ref{ex:unbounded-Y}, every point
satisfies pointwise Condition~\((Y)\), so
\eqref{eq:socle-criterion} implies that the socle is strongly
graded. Nevertheless, neither subshift algebra is strongly
graded.

\section{Concluding remarks}

Strong grading separates into a positive range condition and a
negative predecessor condition.  For the possibly nonunital subshift
algebra these conditions remain Boolean-local and yield
\((\mathrm{FRE})+(Y_{\mathcal B})\).  For the unital algebra the
global unit turns them into finiteness of the effective alphabet and
eventual surjectivity.  The equivalence between bounded
Condition~\((Y)\) and stabilisation of the image chain gives the latter
condition a concise dynamical form.

This global/local distinction also explains the applications.
Product-topology conjugacy preserves the unital criterion, while OTW
conjugacy preserves both criteria; an infinite out-splitting shows
that product conjugacy alone does not preserve the \revision{criterion for \(\mathcal A_R(X)\)}.
The same predecessor mechanism forces strong grading of the socle,
and the ultragraph comparison confirms that the two signs recover the
known row-finiteness and Condition~\((Y)\) requirements.  In this
sense, eventual surjectivity and its Boolean-local analogue provide a
common dynamical language for strong grading across these models.

\section*{Acknowledgements}

The authors thank the Fundação de Amparo à Pesquisa e Inovação
do Estado de Santa Catarina (FAPESC) for financial support.
\revision{Daniel Gon\c{c}alves also acknowledges support from the
Conselho Nacional de Desenvolvimento Científico e Tecnológico (CNPq).}

\medskip
\noindent\revision{\textbf{AI use.} The authors used GPT for light editing
and revision of the manuscript.}


\begin{thebibliography}{99}

\bibitem{BoavaCastroGoncalvesVanWyk}
G.~Boava, G.~G.~de Castro, D.~Gon\c{c}alves, and D.~W.~van Wyk,
\emph{Algebras of one-sided subshifts over arbitrary alphabets},
Rev. Mat. Iberoam. \textbf{40} (2024), no.~3, 1045--1088.

\bibitem{ClarkHazratRigby}
L.~O.~Clark, R.~Hazrat, and S.~W.~Rigby,
\emph{Strongly graded groupoids and strongly graded Steinberg algebras},
J. Algebra \textbf{530} (2019), 34--68.

\bibitem{DokuchaevExel}
M.~Dokuchaev and R.~Exel,
\emph{Associativity of crossed products by partial actions,
enveloping actions and partial representations},
Trans. Amer. Math. Soc. \textbf{357} (2005), no.~5, 1931--1952.

\bibitem{GoncalvesRoyerLPA}
D.~Gon\c{c}alves and D.~Royer,
\emph{Leavitt path algebras as partial skew group rings},
Comm. Algebra \textbf{42} (2014), no.~8, 3578--3592.

\bibitem{GoncalvesRoyerUltraPS}
D.~Gon\c{c}alves and D.~Royer,
\emph{Simplicity and chain conditions for ultragraph Leavitt path
algebras via partial skew group ring theory},
J. Aust. Math. Soc. \textbf{109} (2020), no.~3, 299--319.

\bibitem{GoncalvesRoyerGradings}
D.~Gon\c{c}alves and D.~Royer,
\emph{Properties of the gradings on ultragraph algebras via the
underlying combinatorics},
J. Algebraic Combin. \textbf{58} (2023), 435--451.

\bibitem{GoncalvesRoyerSocle}
D.~Gon\c{c}alves and D.~Royer,
\emph{The socle of subshift algebras, with applications to subshift
conjugacy},
Proc. R. Soc. Edinb. Sect. A Math. \textbf{156} (2026), no.~3,
844--869.

\bibitem{Lannstrom}
D.~L\"annstr\"om,
\emph{Induced quotient group gradings of epsilon-strongly graded
rings},
J. Algebra Appl. \textbf{19} (2020), no.~9, 2050162.

\bibitem{LundstromOinert}
P.~Lundstr\"om and J.~\"Oinert,
\emph{Strongly graded Leavitt path algebras},
J. Algebra Appl. \textbf{21} (2022), no.~7, 2250141.

\bibitem{OttTomfordeWillis}
W.~Ott, M.~Tomforde, and P.~N.~Willis,
\emph{One-sided shift spaces over infinite alphabets},
New York Journal of Mathematics Monographs, vol.~5,
State University of New York, University at Albany, Albany, NY, 2014.

\bibitem{Shultz}
F.~Shultz,
\emph{Dimension groups for interval maps},
New York J. Math. \textbf{11} (2005), 477--517.

\end{thebibliography}
\end{document}